\documentclass[11pt,reqno]{amsart}
\usepackage[T1]{fontenc}
\usepackage{lmodern}
\usepackage{amsmath,amssymb,mathtools}
\usepackage[margin=1.05in]{geometry}
\usepackage{microtype}
\usepackage{needspace}
\numberwithin{equation}{section}
\newtheorem{remark}{Remark}[section]
\usepackage[colorlinks=true,linkcolor=blue,citecolor=blue,urlcolor=blue]{hyperref}
\hypersetup{pdftitle={Optimality of the excess-charge exponent in the liquid drop model},pdfauthor={Jun Wang},pdfsubject={Sharpness of the exponent one third in the point-nucleus liquid drop model}}
\numberwithin{equation}{section}
\newtheorem{theorem}{Theorem}[section]
\newtheorem{lemma}[theorem]{Lemma}
\newcommand{\R}{\mathbb R}
\newcommand{\E}{\mathcal E}
\newcommand{\F}{\mathcal F}
\newcommand{\Coul}{\mathcal C}
\newcommand{\A}{\mathcal A}
\newcommand{\HH}{\mathcal H}
\newcommand{\dd}{\,\mathrm d}
\DeclareMathOperator{\Per}{Per}
\allowdisplaybreaks[2]
\title[Optimality lower bound for the existence of minimizer]{Optimal lower bound for the existence of a minimizer in the liquid drop model}
\author{Jun Wang}
\address{School of Mathematical Sciences, Jiangsu University, P.R. China}
\email{wangj2011@ujs.edu.cn}

\author{Xuan Wang}
\address{Department of Mathematics, Faculty of Science and Technology, University of Macau, Macau, P.R. China.}
\email{xwang@um.edu.mo}

\date{October 20, 2026}
\begin{document}

\begin{abstract}
In this paper we consider the liquid drop model with Coulomb attraction to a point nucleus
of charge $Z$. For every $Z\ge2$, we construct a mass $N_Z$ for which the
constrained energy has a minimizer and
\[
 N_Z-Z>3Z^{1/3}-4.
\]
Together with the upper bound of Frank, Nam, and Van Den Bosch(Comm. Pure Appl. Math. 71 (2018), 577–614), this shows
that the exponent $1/3$ is optimal: every uniform bound
$N-Z\le b(Z)$ with $b(Z)=o(Z^{1/3})$ fails. These results provide an {\bf affirmative answer to the problem} proposed by Frank, Nam, and Van den Bosch (Comm. Pure Appl. Math. 71 (2018), 577–614). More generally, the lower
asymptotic coefficient is bounded below by the optimal energy per unit
mass of the problem without a nucleus, multiplied by $(3/(4\pi))^{1/3}$.
The proof combines compactness at positive chemical potential, neutral
electrostatic comparison, and an exact dilation identity. 
\end{abstract}
\maketitle

\section{Introduction}
In this paper we study the dependence of the maximal bound mass on the nuclear charge
in the liquid drop model. After recalling the known upper bound, we state
a matching lower bound and describe the variational argument that produces
minimizers with excess mass of order $Z^{1/3}$.
Let $\A$ be the class of measurable subsets of $\R^3$ with finite volume
and finite De Giorgi perimeter, including the empty set. For $Z\ge0$, define
\begin{equation}\label{eq:energy}
 \E_Z(\Omega)=\Per(\Omega)+D(\chi_\Omega)
             -Z\int_\Omega\frac{\dd x}{|x|},
 \qquad D(f)=\frac12\iint_{\R^3\times\R^3}
                   \frac{f(x)f(y)}{|x-y|}\dd x\dd y,
\end{equation}
and
\begin{equation}\label{eq:constrained}
 E_Z(N)=\inf\{\E_Z(\Omega):\Omega\in\A,\ |\Omega|=N\},\qquad N\ge0.
\end{equation}
Both $Z$ and $N$ are real parameters. This is the normalization used in
\cite{LO,FNV}. The uniform density is fixed to one; the neutral ball has radius
\begin{equation}\label{eq:radius}
 R_Z=\left(\frac{3Z}{4\pi}\right)^{1/3}.
\end{equation}
Lu and Otto \cite{LO} proved nonexistence when
$N-Z>C\max\{1,Z^{2/3}\}$, and proved that a centered ball is the unique
minimizer for $Z>0$ and $N\le Z+c$, with a universal $c>0$.
Frank, Nam, and Van Den Bosch \cite[Theorem~1.4]{FNV} subsequently showed
that existence implies
\begin{equation}\label{eq:known-upper}
 N\le\min\{2Z+8,\ Z+8+CZ^{1/3}\}.
\end{equation}
They asked {\bf whether the exponent $1/3$ can be improved}. Thus the question
is whether a bound of smaller order, for example $N-Z\le A+BZ^\alpha$
with $\alpha<1/3$ and constants independent of $Z$, holds for every
constrained minimizer. We prove that no such improvement is possible.
The uniform bound in Thomas--Fermi--Dirac--von Weizs\"acker theory,
also proved in \cite{FNV}, concerns a different functional. For more general results one can refer to \cite{FrankSurvey} and the references therein.
Local minimality thresholds for balls and related global minimality
questions were studied by La Manna \cite{LaManna}.

Recent progress on the problem without a nucleus concerns a different
parameter regime. Chodosh and Ruohoniemi \cite{CR} proved that balls
minimize for volumes up to one. In the paper \cite{CG}, Chodosh and Gianocca give a complete classification of minimizers for $Z=0$. For the point-nucleus problem, set
\begin{equation}\label{eq:infinity-energy}
 e_\infty=\inf_{\substack{\Omega\in\A\\|\Omega|>0}}
       \frac{\E_0(\Omega)}{|\Omega|},\qquad \kappa=(36\pi)^{1/3}.
\end{equation}
We shall prove directly that
$\kappa\le e_\infty\le3(9\pi/5)^{1/3}$. The optimality of the exponent
uses only the lower bound, obtained by averaging a $BV$ translation
estimate over directions. The exact value in \cite{CG} gives a further
numerical consequence, stated at the end of Section~\ref{sec:scale}.

Define the maximal bound mass by
\begin{equation}\label{eq:critical}
 N_{\mathrm c}(Z)=\sup\{N\ge0:E_Z(N)\text{ has a minimizer}\}.
\end{equation}
This is finite by \eqref{eq:known-upper}. In what follows, we construct constrained minimizers with a matching excess-mass scale and establish the optimality of the exponent 1/3.

\begin{theorem}\label{thm:main}
For every $Z\ge0$ and $0<\mu<e_\infty$, the
free-mass problem
\begin{equation}\label{eq:grand}
 I_{Z,\mu}=\inf_{\Omega\in\A}\F_{Z,\mu}(\Omega),\qquad
 \F_{Z,\mu}(\Omega)=\E_Z(\Omega)-\mu|\Omega|,
\end{equation}
has a minimizer. Every such minimizer $\Omega_{Z,\mu}$ minimizes
$E_Z(N_{Z,\mu})$ at its own mass $N_{Z,\mu}=|\Omega_{Z,\mu}|$.
If $Z\ge2$ and $\mu R_Z>2$, then
\begin{equation}\label{eq:main-bounds}
 \frac{\mu R_Z-2}{1+2\mu R_Z/(3Z)}\le N_{Z,\mu}-Z
 \le\min\{Z+8,\ 8+CZ^{1/3}\},
\end{equation}
where $C$ is universal. In particular, for every $Z\ge2$, the choice
\begin{equation}\label{eq:chosen-mu}
 \mu_Z=\kappa\left(1-\frac1{9Z^{2/3}}\right)
\end{equation}
produces a constrained minimizer of mass $N_Z$ satisfying
\begin{equation}\label{eq:critical-bounds}
 3Z^{1/3}-4<N_Z-Z
 \le N_{\mathrm c}(Z)-Z\le8+CZ^{1/3}.
\end{equation}
Moreover, for $Z\ge2$,
\begin{equation}\label{eq:critical-refined}
 N_{\mathrm c}(Z)-Z\ge
 \frac{e_\infty R_Z-2}{1+2e_\infty R_Z/(3Z)},
\end{equation}
and hence
\begin{align}
 \liminf_{Z\to\infty}\frac{N_{\mathrm c}(Z)-Z}{Z^{1/3}}
 &\ge \left(\frac3{4\pi}\right)^{1/3}e_\infty\ge3,
 \label{eq:liminf}\\
 \lim_{Z\to\infty}\frac{\log(N_{\mathrm c}(Z)-Z)}{\log Z}
 &=\frac13.\label{eq:exponent}
\end{align}
Consequently, no bound
$N-Z\le b(Z)$ with $b(Z)=o(Z^{1/3})$ can hold for all masses at which \(E_Z(N)\) has a minimizer.
\end{theorem}

\begin{remark}
 This lower bound pertains to actual constrained minimizers. Their masses are determined by \eqref{eq:grand}; we make no claim about their shapes, nor do we assert existence at every intermediate mass. In Section~\ref{sec:scale}, we exhibit a family with integer nuclear charges that violates every proposed lower exponent, with explicit thresholds on its parameters. Our argument proceeds in three steps. The inequality
\(\E_0(\Omega)\ge e_\infty|\Omega|\) rules out escape of mass when
\(0<\mu<e_\infty\). A neutral electrostatic comparison, together with a
slightly enlarged ball, then forces the minimizing mass to exceed \(Z\).
An exact dilation identity yields \eqref{eq:main-bounds}.
Section~\ref{sec:bounds} establishes the energy estimates and proves
attainment of \eqref{eq:grand}; Section~\ref{sec:comparison} proves the
comparison and the main theorem; Section~\ref{sec:scale} specifies the
counterexamples and explains their scale.   
\end{remark}

\section{Energy bounds and existence of minimizer}\label{sec:bounds}

In this section we prove the energy bounds and existence of minimier of \eqref{eq:grand}. To accomplish this, we first bound both the energy per unit mass in the
absence of a nucleus and the nuclear attraction. These estimates yield
the coercivity required for compactness and an explicit range of
admissible chemical potentials. The next lemma records both estimates
with explicit constants.

\begin{lemma}\label{lem:bounds}
Let $\Omega\in\A$, $m=|\Omega|$, and $p=\Per(\Omega)$. Then
\begin{align}
 \int_\Omega\frac{\dd x}{|x-a|}&\le c_{\mathrm A}m^{2/3}
 &&(a\in\R^3),\label{eq:attraction}\\
 p+D(\chi_\Omega)&\ge\kappa m,\label{eq:linear}
\end{align}
where $c_{\mathrm A}=2\pi(3/(4\pi))^{2/3}$ and $\kappa=(36\pi)^{1/3}$.
In particular,
\begin{equation}\label{eq:infinity-bounds}
 \kappa\le e_\infty\le3\left(\frac{9\pi}{5}\right)^{1/3}.
\end{equation}
For $0<\mu<e_\infty$,
\begin{equation}\label{eq:coercive}
 \F_{Z,\mu}(\Omega)\ge(e_\infty-\mu)m-c_{\mathrm A}Zm^{2/3}.
\end{equation}
\end{lemma}
\begin{proof}
The case $m=0$ is immediate. For $m>0$, set $r_m=(3m/(4\pi))^{1/3}$.
Radial monotonicity of $|x-a|^{-1}$ gives
\begin{equation}\label{eq:bathtub}
 \int_\Omega\frac{\dd x}{|x-a|}
 \le\int_{B_{r_m}(a)}\frac{\dd x}{|x-a|}
 =4\pi\int_0^{r_m}r\dd r=2\pi r_m^2.
\end{equation}
In particular, every set in $\A$ has finite Coulomb energy.
For $h\in\R^3$, we define
$C_\Omega(h)=\int\chi_\Omega(x)\chi_\Omega(x+h)\dd x$.
For $r>0$ and $\omega\in\mathbb S^2$, the directional $BV$ translation
estimate gives
\begin{equation}\label{eq:overlap}
 \|\chi_\Omega(\,\cdot+r\omega)-\chi_\Omega\|_1
 \le r\int_{\partial^*\Omega}|\omega\cdot\nu_\Omega(x)|\dd\HH^2(x).
\end{equation}
Here $\partial^*\Omega$ and $\nu_\Omega$ denote the reduced boundary and
the measure-theoretic exterior unit normal. Indeed, 
let $\Omega\subset\mathbb R^3$ be a measurable set of finite
volume and finite perimeter. Set
\begin{equation*}
u=\chi_\Omega,
\qquad
m=|\Omega|,
\qquad
p=\operatorname{Per}(\Omega)
  =\mathcal H^2(\partial^*\Omega).
\end{equation*}
Throughout the proof, $d\omega$ denotes the usual surface
measure on $\mathbb S^2$, normalized by
\[
\int_{\mathbb S^2}d\omega=4\pi.
\]
Fix $r>0$ and $\omega\in\mathbb S^2$.
For every
$v\in C^\infty(\mathbb R^3)\cap W^{1,1}(\mathbb R^3)$,
the fundamental theorem of calculus gives
\[
v(x+r\omega)-v(x)
=
\int_0^r \omega\cdot\nabla v(x+t\omega)\,dt.
\]
Consequently, Tonelli's theorem and translation invariance
of Lebesgue measure yield
\begin{align*}
\|v(\cdot+r\omega)-v\|_{L^1(\mathbb R^3)}
&\le
\int_{\mathbb R^3}\int_0^r
|\omega\cdot\nabla v(x+t\omega)|\,dt\,dx\\
&=
\int_0^r\int_{\mathbb R^3}
|\omega\cdot\nabla v(y)|\,dy\,dt=
r\int_{\mathbb R^3}
|\omega\cdot\nabla v(y)|\,dy.
\end{align*}
To apply this estimate to $\chi_\Omega$, choose
$\rho\in C_c^\infty(\mathbb R^3)$ such that
\[
\rho\ge0,
\qquad
\int_{\mathbb R^3}\rho(x)\,dx=1,
\]
and define
\[
\rho_\varepsilon(x)
=
\varepsilon^{-3}\rho(x/\varepsilon),
\qquad
u_\varepsilon=\rho_\varepsilon*u.
\]
Then
\[
u_\varepsilon\in
C^\infty(\mathbb R^3)\cap W^{1,1}(\mathbb R^3),
\qquad
u_\varepsilon\longrightarrow u
\quad\text{in }L^1(\mathbb R^3)
\quad\text{as }\varepsilon\downarrow0.
\]
By the Gauss--Green formula for sets of finite perimeter,
the distributional gradient of $u$ satisfies
\[
Du
=
-\nu_\Omega\,
\mathcal H^2\!\llcorner\partial^*\Omega.
\]
Differentiating the convolution therefore gives
\begin{align*}
\partial_\omega u_\varepsilon(x)
&:=
\omega\cdot\nabla u_\varepsilon(x)\\
&=
-\int_{\partial^*\Omega}
\rho_\varepsilon(x-y)\,
\omega\cdot\nu_\Omega(y)\,d\mathcal H^2(y).
\end{align*}
Since $\rho_\varepsilon$ is nonnegative, another application
of Tonelli's theorem yields
\begin{align*}
\int_{\mathbb R^3}
|\partial_\omega u_\varepsilon(x)|\,dx
&\le
\int_{\mathbb R^3}
\int_{\partial^*\Omega}
\rho_\varepsilon(x-y)
|\omega\cdot\nu_\Omega(y)|
\,d\mathcal H^2(y)\,dx\\
&=
\int_{\partial^*\Omega}
|\omega\cdot\nu_\Omega(y)|
\left(
\int_{\mathbb R^3}
\rho_\varepsilon(x-y)\,dx
\right)
d\mathcal H^2(y)\\
&=
\int_{\partial^*\Omega}
|\omega\cdot\nu_\Omega(y)|\,d\mathcal H^2(y).
\end{align*}
Applying the smooth translation estimate to $u_\varepsilon$,
we obtain
\[
\|u_\varepsilon(\cdot+r\omega)-u_\varepsilon\|_{L^1(\mathbb R^3)}
\le
r\int_{\partial^*\Omega}
|\omega\cdot\nu_\Omega(y)|\,d\mathcal H^2(y).
\]
The triangle inequality and translation invariance imply
\begin{align*}
\|u(\cdot+r\omega)-u\|_{L^1(\mathbb R^3)}
&\le
2\|u_\varepsilon-u\|_{L^1(\mathbb R^3)}
+
\|u_\varepsilon(\cdot+r\omega)-u_\varepsilon\|_{L^1(\mathbb R^3)}\\
&\le
2\|u_\varepsilon-u\|_{L^1(\mathbb R^3)}
+
r\int_{\partial^*\Omega}
|\omega\cdot\nu_\Omega(y)|\,d\mathcal H^2(y).
\end{align*}
Letting $\varepsilon\downarrow0$ proves \eqref{eq:overlap}.

Recall that for $h\in\mathbb R^3$, we define
\[
C_\Omega(h)
=
\int_{\mathbb R^3}
\chi_\Omega(x)\chi_\Omega(x+h)\,dx.
\]
The elementary identity
\[
|a-b|=a+b-2ab,
\qquad a,b\in\{0,1\},
\]
implies
\begin{align*}
\|\chi_\Omega(\cdot+h)-\chi_\Omega\|_{L^1(\mathbb R^3)}
&=
\int_{\mathbb R^3}
\bigl(
\chi_\Omega(x+h)+\chi_\Omega(x)
-2\chi_\Omega(x+h)\chi_\Omega(x)
\bigr)\,dx\\
&=
2m-2C_\Omega(h).
\end{align*}
Thus
\[
C_\Omega(h)
=
m-\frac12
\|\chi_\Omega(\cdot+h)-\chi_\Omega\|_{L^1(\mathbb R^3)}.
\]
Taking $h=r\omega$ and applying \eqref{eq:overlap}, we find
\[
C_\Omega(r\omega)
\ge
m-\frac r2
\int_{\partial^*\Omega}
|\omega\cdot\nu_\Omega(x)|\,d\mathcal H^2(x).
\]
For every fixed $\nu\in\mathbb S^2$, rotational invariance
of surface measure gives
\[
\int_{\mathbb S^2}|\omega\cdot\nu|\,d\omega
=
\int_{\mathbb S^2}|\omega\cdot e_3|\,d\omega.
\]
Using the parametrization
\[
\omega=
(\sin\theta\cos\varphi,\sin\theta\sin\varphi,\cos\theta),
\qquad
d\omega=\sin\theta\,d\theta\,d\varphi,
\]
we compute
\begin{align*}
\int_{\mathbb S^2}|\omega\cdot\nu|\,d\omega
=
\int_0^{2\pi}\int_0^\pi
|\cos\theta|\sin\theta\,d\theta\,d\varphi=
2\pi\int_{-1}^1|t|\,dt=
2\pi.
\end{align*}
Since $|\nu_\Omega(x)|=1$ for
$\mathcal H^2$-almost every $x\in\partial^*\Omega$,
integration over $\omega$ and Tonelli's theorem give
\begin{align*}
\frac1{4\pi}
\int_{\mathbb S^2}C_\Omega(r\omega)\,d\omega
&\ge
m-\frac r{8\pi}
\int_{\mathbb S^2}
\int_{\partial^*\Omega}
|\omega\cdot\nu_\Omega(x)|
\,d\mathcal H^2(x)\,d\omega\\
&=
m-\frac r{8\pi}
\int_{\partial^*\Omega}
\left(
\int_{\mathbb S^2}
|\omega\cdot\nu_\Omega(x)|\,d\omega
\right)
d\mathcal H^2(x)\\
&=
m-\frac r{8\pi}\,
2\pi\,\mathcal H^2(\partial^*\Omega)=
m-\frac{pr}{4}.
\end{align*}
Therefore, one has
\begin{equation}\label{eq:averaged-overlap}
 \frac1{4\pi}\int_{\mathbb S^2}C_\Omega(r\omega)\dd\omega
 \ge m-\frac{pr}{4}.
\end{equation}
Recall that
\[
D(\chi_\Omega)
=
\frac12
\iint_{\mathbb R^3\times\mathbb R^3}
\frac{\chi_\Omega(x)\chi_\Omega(y)}
{|x-y|}
\,dx\,dy .
\]
Since the integrand is nonnegative, Tonelli's theorem allows us to change the
order of integration and to perform the change of variables
\[
h=y-x,
\qquad y=x+h,
\qquad dy=dh.
\]
Hence
\begin{align}\label{eq:coulomb-correlation}
D(\chi_\Omega)
=
\frac12
\int_{\mathbb R^3}
\int_{\mathbb R^3}
\frac{\chi_\Omega(x)\chi_\Omega(x+h)}
{|h|}
\,dx\,dh
\nonumber=
\frac12
\int_{\mathbb R^3}
\frac{C_\Omega(h)}{|h|}
\,dh.
\end{align}\label{eq:spherical-coulomb}
Passing to spherical coordinates
$h=r\omega, r>0, \omega\in\mathbb S^2,$
we have $dh=r^2\,dr\,d\omega,
|h|=r$. Therefore
\begin{align}
D(\chi_\Omega)
&=
\frac12
\int_0^\infty
\int_{\mathbb S^2}
\frac{C_\Omega(r\omega)}{r}
r^2\,d\omega\,dr
\nonumber\\
&=
\frac12
\int_0^\infty
r
\left(
\int_{\mathbb S^2}C_\Omega(r\omega)\,d\omega
\right)dr.
\end{align}
We infer from \eqref{eq:averaged-overlap} that
\[
\int_{\mathbb S^2}
C_\Omega(r\omega)\,d\omega
\ge
4\pi
\left(
m-\frac{pr}{4}
\right).
\]
Notice that
\[
m-\frac{pr}{4}\ge0
\quad\Longleftrightarrow\quad
0\le r\le \frac{4m}{p}.
\]
Since \(C_\Omega\ge0\), we may restrict the radial integration in
\eqref{eq:spherical-coulomb} to this interval. Thus, one has
\begin{align}
D(\chi_\Omega)
&\ge
\frac12
\int_0^{4m/p}
r\,
4\pi
\left(
m-\frac{pr}{4}
\right)dr
\nonumber\\
&=
2\pi
\int_0^{4m/p}
\left(
m-\frac{pr}{4}
\right)r\,dr.
\label{eq:before-computation}
\end{align}
We now compute the last integral explicitly. Set $
R_*:=\frac{4m}{p}.$
Then
\begin{align}
\int_0^{R_*}
\left(
m-\frac{pr}{4}
\right)r\,dr
=
m\int_0^{R_*}r\,dr
-
\frac p4\int_0^{R_*}r^2\,dr
\nonumber=
\frac m2 R_*^2
-
\frac p{12}R_*^3.
\end{align}
Using
\[
R_*^2=\frac{16m^2}{p^2},
\qquad
R_*^3=\frac{64m^3}{p^3},
\]
we obtain
\begin{align}
\frac m2R_*^2
-\frac p{12}R_*^3
=
\frac m2\frac{16m^2}{p^2}
-
\frac p{12}\frac{64m^3}{p^3}
\nonumber=
\frac{8m^3}{p^2}
-
\frac{16m^3}{3p^2}
\nonumber=
\frac{8m^3}{3p^2}.
\end{align}
Substituting this into \eqref{eq:before-computation} yields
\[
D(\chi_\Omega)
\ge
2\pi\frac{8m^3}{3p^2}
=
\boxed{
\frac{16\pi m^3}{3p^2}
}.
\]
Hence, we get
\begin{equation}\label{eq:scalar-j1}
 D(\chi_\Omega)=\frac12\int_{\R^3}\frac{C_\Omega(h)}{|h|}\dd h\notag\ge2\pi\int_0^{4m/p}\left(m-\frac p4r\right)r\dd r
 =\frac{16\pi}{3}\frac{m^3}{p^2}.
\end{equation}
Thus, with $s=p/m$,
\begin{equation}\label{eq:scalar}
 \frac{p+D(\chi_\Omega)}m\ge s+\frac{16\pi}{3s^2}
 \ge\min_{t>0}\left(t+\frac{16\pi}{3t^2}\right)=(36\pi)^{1/3}.
\end{equation}
This proves \eqref{eq:linear} and the lower bound in
\eqref{eq:infinity-bounds}. For the centered ball $B(v)$ of volume $v$,
\begin{equation}\label{eq:ball-specific}
 \frac{\E_0(B(v))}{v}
 =\kappa\left(v^{-1/3}+\frac15v^{2/3}\right),\qquad
 \min_{v>0}\frac{\E_0(B(v))}{v}
 =3\left(\frac{9\pi}{5}\right)^{1/3}.
\end{equation}
The minimum occurs at $v=5/2$. Finally,
$\E_0(\Omega)\ge e_\infty m$ by definition, and
\eqref{eq:attraction} gives \eqref{eq:coercive}.
\end{proof}

We shall use the standard compactness and slicing properties of finite
perimeter sets; see \cite{Maggi}. The singular attraction is continuous
under global $L^1$ convergence of characteristic functions: for
$A,B\in\A$ and $\varepsilon>0$,
\begin{equation}\label{eq:continuity}
 \left|\int_{\R^3}\frac{\chi_A-\chi_B}{|x|}\dd x\right|
 \le2\pi\varepsilon^2+\varepsilon^{-1}\|\chi_A-\chi_B\|_1.
\end{equation}
Perimeter is lower semicontinuous under this convergence. The
nonnegative Coulomb integral is lower semicontinuous by Fatou's lemma,
after taking an almost everywhere convergent subsequence.
Hence $\F_{Z,\mu}$ is lower semicontinuous under global $L^1$
convergence. Local convergence alone does not control $-\mu|\Omega|$.


Now  we prove attainment of the free-mass infimum by separating a bounded
part from a possible escaping part. The latter costs at least
$(e_\infty-\mu)$ per unit mass in the limit. This is a direct version of
the missing-mass argument used in \cite{FL}. The following lemma excludes loss of mass at infinity and supplies the
existence assertion of Theorem~\ref{thm:main}.

\begin{lemma}\label{lem:compactness}
Fix $Z\ge0$ and $0<\mu<e_\infty$. Every minimizing sequence for $I_{Z,\mu}$
has a subsequence whose characteristic functions converge globally in
$L^1(\R^3)$ to the characteristic function of a minimizer.
For $\mu>e_\infty$, one has $I_{Z,\mu}=-\infty$.
\end{lemma}
\begin{proof}
Set $\delta=e_\infty-\mu>0$. By \eqref{eq:coercive} and the empty set,
\begin{equation}\label{eq:finite-inf}
 -\infty<\inf_{m\ge0}(\delta m-c_{\mathrm A}Zm^{2/3})
 \le I_{Z,\mu}\le0.
\end{equation}
Let $\Omega_j$ be a minimizing sequence. Its masses are bounded by some
$M<\infty$ because the right side of \eqref{eq:coercive} tends to infinity
with $m$. Omitting finitely many terms, we also have
\begin{align}
 \Per(\Omega_j)+D(\chi_{\Omega_j})
 &=\F_{Z,\mu}(\Omega_j)+Z\int_{\Omega_j}|x|^{-1}\dd x+\mu|\Omega_j|\notag\\
 &\le1+c_{\mathrm A}ZM^{2/3}+\mu M.\label{eq:perimeter-bound}
\end{align}
Local $BV$ compactness and a diagonal subsequence yield
\begin{equation}\label{eq:local}
 \chi_{\Omega_j}\to\chi_\Omega\quad\text{in }L^1_{\mathrm{loc}}(\R^3)
 \text{ and a.e.},\qquad |\Omega_j|\to\overline m,
\end{equation}
where $\Omega\in\A$ and $m:=|\Omega|\le\overline m\le M$.

Fix $L>0$. The coarea formula gives
\begin{equation}\label{eq:coarea}
 \int_L^{2L}\HH^2(\Omega_j\cap\partial B_r)\dd r\le M.
\end{equation}
Indeed, assume that $\Omega_j \subset \mathbb{R}^3$ is Lebesgue
measurable and satisfies
\[
    |\Omega_j| \leq M,
\]
where $|\cdot|$ denotes three-dimensional Lebesgue measure.
Fix $L>0$ and write
\[
    B_r := \{x\in\mathbb{R}^3:|x|<r\},
    \qquad
    A_L := \{x\in\mathbb{R}^3:L<|x|<2L\}.
\]
Consider the Lipschitz function
\[
    \rho(x):=|x|.
\]
For every $x\neq 0$, we have
\[
    \nabla\rho(x)=\frac{x}{|x|},
    \qquad
    |\nabla\rho(x)|=1,
\]
and, for every $r>0$,
\[
    \rho^{-1}(r)=\partial B_r.
\]
Applying the coarea formula with the nonnegative measurable
weight
\[
    g_j(x):=\mathbf{1}_{\Omega_j\cap A_L}(x),
\]
we obtain
\begin{align*}
    \int_{\mathbb{R}^3}
        g_j(x)|\nabla\rho(x)|\,dx
    &=
    \int_0^\infty
        \left(
            \int_{\rho^{-1}(r)}
                g_j(x)\,d\mathcal{H}^2(x)
        \right)\,dr.
\end{align*}
Since $0\notin A_L$, the left-hand side equals
\[
    \int_{\mathbb{R}^3}
        g_j(x)|\nabla\rho(x)|\,dx
    =
    \int_{\Omega_j\cap A_L}1\,dx
    =
    |\Omega_j\cap A_L|.
\]
On the other hand, for $L<r<2L$,
\[
    \int_{\rho^{-1}(r)}
        g_j(x)\,d\mathcal{H}^2(x)
    =
    \int_{\partial B_r}
        \mathbf{1}_{\Omega_j}(x)\,d\mathcal{H}^2(x)
    =
    \mathcal{H}^2(\Omega_j\cap\partial B_r),
\]
whereas this integral vanishes for
$r\notin[L,2L]$. The endpoint values do not affect the
integral with respect to $r$. Consequently,
\[
    \int_L^{2L}
        \mathcal{H}^2(\Omega_j\cap\partial B_r)\,dr
    =
    |\Omega_j\cap A_L|
    \leq
    |\Omega_j|
    \leq M,
\]
which proves \eqref{eq:coarea}.

Choose a radius $r_j\in[L,2L]$ at which the perimeter slicing formula
holds and $\HH^2(\Omega_j\cap\partial B_{r_j})\le2M/L$. Such radii
form a set of positive measure. Set
$U_j=\Omega_j\cap B_{r_j}$ and $V_j=\Omega_j\setminus B_{r_j}$.
The slicing formula yields
\begin{equation}\label{eq:perimeter-split}
 \Per(\Omega_j)\ge\Per(U_j)+\Per(V_j)
                   -2\HH^2(\Omega_j\cap\partial B_{r_j}).
\end{equation}
Since the Coulomb cross term is nonnegative and $|x|\ge L$ on $V_j$,
\begin{align}
 \F_{Z,\mu}(\Omega_j)
 &\ge\F_{Z,\mu}(U_j)+\Per(V_j)+D(\chi_{V_j})-\mu|V_j|
         -Z\int_{V_j}|x|^{-1}\dd x-\frac{4M}{L}\notag\\
 &\ge\F_{Z,\mu}(U_j)
       +\left(\delta-\frac ZL\right)|V_j|-\frac{4M}{L},\label{eq:split}
\end{align}
where the second line uses $\E_0(V_j)\ge e_\infty|V_j|$.

For this fixed $L$, take a further subsequence with
$r_j\to r_L\in[L,2L]$. Then
\begin{equation}\label{eq:moving-cut}
 \|\chi_{U_j}-\chi_{\Omega\cap B_{r_L}}\|_1
 \le\|\chi_{\Omega_j}-\chi_\Omega\|_{L^1(B_{2L})}
       +|B_{r_j}\mathbin{\triangle}B_{r_L}|\longrightarrow0.
\end{equation}
Moreover, \eqref{eq:perimeter-split} gives
$\Per(U_j)\le\Per(\Omega_j)+4M/L$, so the limiting cut set is
admissible. Lower semicontinuity under global $L^1$ convergence and
\eqref{eq:split} imply
\begin{equation}\label{eq:cut-limit}
 I_{Z,\mu}\ge\F_{Z,\mu}(\Omega\cap B_{r_L})
 +\left(\delta-\frac ZL\right)
       (\overline m-|\Omega\cap B_{r_L}|)-\frac{4M}{L}.
\end{equation}
The further subsequence may depend on
$L$; the limits $\Omega$ and $\overline m$ do not.

Let $L$ tend to infinity along integers. Since $r_L\ge L$ and
$|\Omega|<\infty$,
$\chi_{\Omega\cap B_{r_L}}\to\chi_\Omega$ globally in $L^1$ and
$|\Omega\cap B_{r_L}|\to m$. Taking the lower limit in
\eqref{eq:cut-limit},
\begin{equation}\label{eq:no-loss}
 I_{Z,\mu}\ge\F_{Z,\mu}(\Omega)+\delta(\overline m-m)
 \ge I_{Z,\mu}+\delta(\overline m-m).
\end{equation}
Hence $m=\overline m$ and $\F_{Z,\mu}(\Omega)=I_{Z,\mu}$.
We infer from the dominated convergence on $\Omega$ that
\begin{equation}\label{eq:global}
 \|\chi_{\Omega_j}-\chi_\Omega\|_1
 =|\Omega_j|+m-2|\Omega_j\cap\Omega|\longrightarrow0.
\end{equation}

Next we consider the case $\mu>e_\infty$. By definition there exists $A\in\A$ with
$\E_0(A)-\mu|A|<0$. We may take $A$ bounded. Indeed, coarea provides
$r_j\to\infty$ such that
$\HH^2(A\cap\partial B_{r_j})\to0$; slicing and lower
semicontinuity then give
\[
 |A\cap B_{r_j}|\to|A|,\quad
 \Per(A\cap B_{r_j})\to\Per(A),\quad
 D(\chi_{A\cap B_{r_j}})\to D(\chi_A).
\]
Truncation thus preserves the strict inequality for large $j$.
Put $A\subset B_\rho$, $m_A=|A|$, and
$\eta=\mu m_A-\E_0(A)>0$.
For $n$ disjoint translates $A_i$ whose mutual distances are at least
$L_n=n^3$, perimeter additivity and positivity of the nuclear attraction
give
\begin{equation}\label{eq:above-threshold}
 \F_{Z,\mu}\left(\bigcup_{i=1}^n A_i\right)
 \le-n\eta+\sum_{i<j}\iint_{A_i\times A_j}\frac{\dd x\dd y}{|x-y|}
 \le-n\eta+\frac{n(n-1)m_A^2}{2L_n}\longrightarrow-\infty.
\end{equation}
Such translates can be chosen by spacing their centers by
$L_n+2\rho$. This proves the second assertion.
\end{proof}

If $\Omega$ minimizes \eqref{eq:grand} and $|\Lambda|=|\Omega|$, then
\begin{equation}\label{eq:constrained-transfer}
 \E_Z(\Omega)-\mu|\Omega|\le\E_Z(\Lambda)-\mu|\Lambda|
 \quad\Longrightarrow\quad\E_Z(\Omega)\le\E_Z(\Lambda).
\end{equation}
The constructed sets are thus global minimizers of the original
constrained problem at their own masses. More precisely, if $N=|\Omega|$,
then for every $n\ge0$,
\begin{equation}\label{eq:support-line}
 E_Z(n)\ge E_Z(N)+\mu(n-N).
\end{equation}
Consequently, for $0\le n<N$,
\begin{equation}\label{eq:strict-binding}
 E_Z(n)+E_0(N-n)
 \ge E_Z(N)+(e_\infty-\mu)(N-n)>E_Z(N).
\end{equation}
This quantifies the positive cost of losing mass. No statement at the
endpoint $\mu=e_\infty$ is needed.

\section{Proof of Theorem \ref{thm:main}}\label{sec:comparison}

In this section we shall give the proof of Theorem  \ref{thm:main}. To accomlish this we first compare arbitrary sets with the neutral ball at the electrostatic
level and deduce that centered balls minimize at masses not exceeding
$Z$. A ball competitor first rules out subneutral free-mass minimizers.
The dilation identity then gives the quantitative excess-mass bound.

Write
\begin{equation}\label{eq:electrostatic}
 \Coul_Z(\Omega)=D(\chi_\Omega)-Z\int_\Omega\frac{\dd x}{|x|},
 \qquad\E_Z(\Omega)=\Per(\Omega)+\Coul_Z(\Omega).
\end{equation}
\Needspace{10\baselineskip}
The next lemma gives the ne
utral electrostatic comparison and its
consequence for subneutral masses; the comparison also underlies
\cite[Proposition~3]{LO} and \cite[Lemma~2.2]{FNV}.
\begin{lemma}\label{lem:neutral}
Let $Z>0$, $R=R_Z$, and $B=B_R(0)$. For every $\Omega\in\A$,
\begin{equation}\label{eq:neutral}
 \Coul_Z(\Omega)-\Coul_Z(B)
 =D(\chi_\Omega-\chi_B)+\int_{B\setminus\Omega}w_Z(x)\dd x\ge0,
\end{equation}
where
\begin{equation}\label{eq:w}
 w_Z(x)=\begin{cases}
 \displaystyle\frac{2\pi}{3|x|}(R-|x|)^2(|x|+2R),&0<|x|<R,\\[4pt]
 0,&|x|\ge R.
 \end{cases}
\end{equation}
If $0<n\le Z$ and $B(n)$ is the centered ball of volume $n$, then
\begin{equation}\label{eq:subneutral-ball}
 E_Z(n)=\E_Z(B(n)).
\end{equation}
\end{lemma}
\begin{proof}
We first calculate the detailed expression for the term
$\int_B\frac{\dd y}{|x-y|}$, where $B=B_R(0)\subset\mathbb{R}^3$. Let
\[
Z=|B|=\frac{4\pi R^3}{3},
\qquad
\Phi(x):=\int_{B_R(0)}\frac{dy}{|x-y|}.
\]
The integral is finite for every $x\in\mathbb{R}^3$, since
\[
B_R(0)\subset B_{R+|x|}(x)
\]
and hence
\[
0\le \Phi(x)
\le \int_{B_{R+|x|}(x)}\frac{dy}{|x-y|}
=4\pi\int_0^{R+|x|}s\,ds
=2\pi(R+|x|)^2<\infty.
\]
For any orthogonal matrix $Q\in O(3)$, the change of variables
$y=Qz$ gives
\[
\begin{aligned}
\Phi(Qx)
&=\int_{B_R(0)}\frac{dy}{|Qx-y|}
 =\int_{B_R(0)}\frac{dz}{|Qx-Qz|}\\
&=\int_{B_R(0)}\frac{dz}{|x-z|}
 =\Phi(x).
\end{aligned}
\]
Thus $\Phi(x)$ depends only on $r=|x|$, and we write
$\Phi(x)=\Phi(r)$. We proceed in the following three steps to achieve these results.

\noindent
\textit{Step 1: Evaluation of the angular integral.}
For $r>0$, rotational invariance allows us to take $x=re_3$,
where $e_3=(0,0,1)$. In spherical coordinates,
\[
y=s\omega,\qquad
\omega=(\sin\theta\cos\phi,\sin\theta\sin\phi,\cos\theta),
\]
with
\[
dy=s^2\sin\theta\,ds\,d\theta\,d\phi,
\qquad
|re_3-s\omega|^2=r^2+s^2-2rs\cos\theta.
\]
For $r,s>0$, the substitution $t=\cos\theta$ yields
\[
\begin{aligned}
\int_{\mathbb{S}^2}\frac{d\omega}{|re_3-s\omega|}
&=\int_0^{2\pi}\int_0^\pi
  \frac{\sin\theta}
       {\sqrt{r^2+s^2-2rs\cos\theta}}
  \,d\theta\,d\phi=2\pi\int_{-1}^{1}
  \frac{dt}{\sqrt{r^2+s^2-2rst}}\\
&=-\frac{2\pi}{rs}
  \left[\sqrt{r^2+s^2-2rst}\right]_{t=-1}^{t=1}=\frac{2\pi}{rs}
  \left(\sqrt{(r+s)^2}-\sqrt{(r-s)^2}\right)\\
&=\frac{2\pi}{rs}\bigl(r+s-|r-s|\bigr)\\
&=
\begin{cases}
\displaystyle \frac{4\pi}{r}, & 0<s\le r,\\[6pt]
\displaystyle \frac{4\pi}{s}, & s\ge r.
\end{cases}
\end{aligned}
\]
At $s=r>0$, the angular integral is understood as a
convergent improper integral:
\[
\int_{-1}^{1}\frac{dt}{\sqrt{2r^2(1-t)}}
=\frac{1}{r\sqrt{2}}
  \int_{-1}^{1}(1-t)^{-1/2}\,dt
=\frac{2}{r}.
\]
Consequently,
\[
\int_{\mathbb{S}^2}\frac{d\omega}{|re_3-s\omega|}
=\frac{4\pi}{\max\{r,s\}},
\qquad r,s>0.
\]
We infer from Tonelli's theorem and spherical coordinates that
\[
\begin{aligned}
\Phi(r)
=\int_0^R s^2
  \left(
  \int_{\mathbb{S}^2}
  \frac{d\omega}{|re_3-s\omega|}
  \right)ds=4\pi\int_0^R\frac{s^2}{\max\{r,s\}}\,ds,
\qquad r>0.
\end{aligned}
\]

\noindent
\textit{Step 2: The interior region $0<r\le R$.}
Splitting the radial integral at $s=r$, we obtain
\[
\begin{aligned}
\Phi(r)
&=4\pi\left(
  \int_0^r\frac{s^2}{r}\,ds
  +\int_r^R\frac{s^2}{s}\,ds
  \right)=4\pi\left(
  \frac{1}{r}\left[\frac{s^3}{3}\right]_{s=0}^{s=r}
  +\left[\frac{s^2}{2}\right]_{s=r}^{s=R}
  \right)\\
&=4\pi\left(\frac{r^2}{3}+\frac{R^2-r^2}{2}\right)=2\pi R^2-\frac{2\pi}{3}r^2.
\end{aligned}
\]
At the origin, direct integration gives
\[
\Phi(0)
=\int_{B_R(0)}\frac{dy}{|y|}
=4\pi\int_0^R s\,ds
=2\pi R^2.
\]
Thus the same formula holds for every $0\le r\le R$.

\noindent
\textit{Step 3: The exterior region $r\ge R$.}
Since $\max\{r,s\}=r$ for $0\le s\le R$, we have
\[
\begin{aligned}
\Phi(r)=\frac{4\pi}{r}\int_0^R s^2\,ds=\frac{4\pi}{r}
  \left[\frac{s^3}{3}\right]_{s=0}^{s=R}=\frac{4\pi R^3}{3r}
 =\frac{Z}{r}.
\end{aligned}
\]
At $r=R$, the two expressions agree:
\[
2\pi R^2-\frac{2\pi}{3}R^2
=\frac{4\pi R^2}{3}
=\frac{Z}{R}.
\]
Therefore, one has
\begin{equation}
\int_{B_R(0)}\frac{dy}{|x-y|}
=
\begin{cases}
\displaystyle
2\pi R^2-\frac{2\pi}{3}r^2,
& 0\le r\le R,\\[7pt]
\displaystyle
\frac{Z}{r},
& r\ge R,
\end{cases}
\qquad r=|x|,
\qquad Z=\frac{4\pi R^3}{3}.
\tag{4.5}
\end{equation}
We define $Z/|x|-\chi_B*|\cdot|^{-1}=w_Z$, $f=\chi_\Omega-\chi_B$ and $U_B(x)
:=
\bigl(\chi_B*|\cdot|^{-1}\bigr)(x)
=
\int_B\frac{dy}{|x-y|}.$ A direct computation shows that \[
\begin{aligned}
\chi_\Omega(x)\chi_\Omega(y)
-
\chi_B(x)\chi_B(y)=
f(x)f(y)
+
\chi_B(x)f(y)
+
f(x)\chi_B(y).
\end{aligned}
\]
Thus, the two mixed terms coincide:
\[
\begin{aligned}
\iint_{\mathbb R^3\times\mathbb R^3}
\frac{\chi_B(x)f(y)}{|x-y|}
\,dx\,dy
&=
\iint_{\mathbb R^3\times\mathbb R^3}
\frac{f(x)\chi_B(y)}{|x-y|}
\,dx\,dy
\\
&=
\int_{\mathbb R^3}
f(x)
\left(
\int_B\frac{dy}{|x-y|}
\right)
dx
\\
&=
\int_{\mathbb R^3}U_B(x)f(x)\,dx.
\end{aligned}
\]
Therefore, we obtain
\[
\begin{aligned}
D(\chi_\Omega)-D(\chi_B)
&=
D(f)
+
\frac12
\iint_{\mathbb R^3\times\mathbb R^3}
\frac{\chi_B(x)f(y)}{|x-y|}
\,dx\,dy
\\
&\quad
+
\frac12
\iint_{\mathbb R^3\times\mathbb R^3}
\frac{f(x)\chi_B(y)}{|x-y|}
\,dx\,dy
\\
&=
D(f)
+
\frac12\int_{\mathbb R^3}U_B(x)f(x)\,dx
+
\frac12\int_{\mathbb R^3}U_B(x)f(x)\,dx
\\
&=
D(f)+\int_{\mathbb R^3}U_B(x)f(x)\,dx.
\end{aligned}
\]
Since $f=\chi_\Omega-\chi_B$, it follows that
\[
\begin{aligned}
-Z\int_\Omega\frac{dx}{|x|}
+
Z\int_B\frac{dx}{|x|}
=
-Z\int_{\mathbb R^3}
\frac{\chi_\Omega(x)-\chi_B(x)}{|x|}
\,dx=
-Z\int_{\mathbb R^3}\frac{f(x)}{|x|}\,dx.
\end{aligned}
\]
Combining this identity with the preceding expansion yields
\begin{align}
 \Coul_Z(\Omega)-\Coul_Z(B)
 &=D(f)+\int\left(\chi_B*|\cdot|^{-1}-\frac Z{|x|}\right)f(x)\dd x\notag\\
 &=D(f)-\int_Bw_Z(x)(\chi_\Omega(x)-1)\dd x.\label{eq:neutral-expand}
\end{align}
For completeness, $f\in L^1\cap L^\infty\subset L^{6/5}$ and the
Coulomb form is nonnegative. If $u=f*|\cdot|^{-1}$, then
\begin{equation}\label{eq:positive}
 D(f)=\frac1{8\pi}\int_{\R^3}|\nabla u|^2\dd x\ge0.
\end{equation}
This identity follows by approximation from $-\Delta u=4\pi f$.
Since $w_Z\ge0$, \eqref{eq:neutral} follows.

Now let $|\Omega|=n\le Z$. Apply \eqref{eq:neutral} with nuclear charge
$n$, and combine it with the isoperimetric inequality to obtain
$\E_n(\Omega)\ge\E_n(B(n))$. By \eqref{eq:bathtub},
\begin{align}
 \E_Z(\Omega)-\E_Z(B(n))
 &=\E_n(\Omega)-\E_n(B(n))\notag\\
 &\quad +(Z-n)\left(\int_{B(n)}\frac{\dd x}{|x|}
                     -\int_\Omega\frac{\dd x}{|x|}\right)\ge0.
 \label{eq:charge-shift}
\end{align}
This proves \eqref{eq:subneutral-ball}.
\end{proof}

We now combine the comparison, the ball competitor, and dilation
stationarity to prove the main theorem.

\begin{proof}[Proof of Theorem~\ref{thm:main}]
Existence follows from Lemma~\ref{lem:compactness}; constrained
minimality follows from \eqref{eq:constrained-transfer}. Assume
$Z\ge2$ and $\mu R>2$, where $R=R_Z$. Let $\Omega$ minimize
$\F_{Z,\mu}$, and put $N=|\Omega|$ and $B=B_R(0)$.
For the centered ball $B(n)$ of volume $n>0$, direct integration gives
\begin{equation}\label{eq:ball-energy}
 b_Z(n):=\E_Z(B(n))
 =4\pi R_n^2-2\pi ZR_n^2+\frac{3n^2}{5R_n}.
\end{equation}
Since $|B(n)|=\frac{4\pi}{3}R_n^3=n$, it follows that $R_n=\left(\frac{3n}{4\pi}\right)^{1/3}$. Hence we infer that 
$\dd R_n/\dd n=(4\pi R_n^2)^{-1}$ and
\begin{equation}\label{eq:ball-derivative}
 b'_Z(n)=\frac2{R_n}-\frac Z{R_n}+\frac n{R_n}
        =\frac{n-Z+2}{R_n}.
\end{equation}
For $Z\ge2$,
\begin{equation}\label{eq:ball-convexity}
 \frac{\dd}{\dd n}\frac{n-Z+2}{R_n}
 =\frac{2n+Z-2}{3nR_n}>0\qquad(n>0).
\end{equation}
Hence, for $0<n\le Z$,
\begin{equation}\label{eq:subneutral-decrease}
 \frac{\dd}{\dd n}\F_{Z,\mu}(B(n))
 =\frac{n-Z+2}{R_n}-\mu\le\frac2R-\mu<0.
\end{equation}
The function extends continuously to $n=0$ with value zero.
Lemma~\ref{lem:neutral} therefore gives
\begin{equation}\label{eq:small-mass}
 |\Lambda|\le Z\quad\Longrightarrow\quad
 \F_{Z,\mu}(\Lambda)\ge\F_{Z,\mu}(B(|\Lambda|))
                           \ge\F_{Z,\mu}(B),
\end{equation}
where $B(0)=\varnothing$.

To improve strictly on $B$, set $q=\mu R-2>0$. Since
$R_{Z+t}\ge R$ for $t\ge0$,
\begin{align}
 \F_{Z,\mu}(B(Z+q))-\F_{Z,\mu}(B)
 &=\int_0^q\left(\frac{t+2}{R_{Z+t}}-\mu\right)\dd t\notag\\
 &\le\frac{q^2}{2R}+\left(\frac2R-\mu\right)q
 =-\frac{(\mu R-2)^2}{2R}<0.\label{eq:trial}
\end{align}
Minimality and \eqref{eq:small-mass} force $N>Z$.

For $N>Z$, the isoperimetric inequality gives
$\Per(\Omega)\ge(36\pi)^{1/3}N^{2/3}\ge\Per(B)$.
Set
\begin{equation}\label{eq:remainder-notation}
 Q=N-Z,\quad P=\Per(\Omega),\quad P_B=4\pi R^2,\quad
 T=\Coul_Z(\Omega)-\Coul_Z(B)\ge0,
\end{equation}
and write $A_\Lambda=\int_\Lambda|x|^{-1}\dd x$.
Comparison with $B$ gives
\begin{equation}\label{eq:remainder-control}
 (P-P_B)+T\le\mu Q,\qquad P-P_B\ge0.
\end{equation}
For $\lambda>0$, the exact scaling laws are
\begin{equation}\label{eq:dilation}
 \F_{Z,\mu}(\lambda\Omega)
 =\lambda^2P+\lambda^5D(\chi_\Omega)
       -Z\lambda^2A_\Omega-\mu\lambda^3N.
\end{equation}
Minimality at $\lambda=1$ therefore yields
\begin{equation}\label{eq:virial}
 3\mu N=2P+5D(\chi_\Omega)-2ZA_\Omega.
\end{equation}
This argument uses only finite perimeter and the finiteness of the
integrals, not boundary regularity. Since
\[
 D(\chi_B)=\frac{3Z^2}{5R},\qquad
 A_B=\frac{3Z}{2R},\qquad
 5\Coul_Z(B)=-3ZA_B,
\]
equation \eqref{eq:virial} becomes
\begin{equation}\label{eq:relative-virial}
 3\mu(Z+Q)=2P+5T+3Z(A_\Omega-A_B).
\end{equation}
The signs of $\chi_\Omega-\chi_B$ inside and outside $B$ imply
\begin{equation}\label{eq:radial-charge}
 A_\Omega-A_B-\frac QR
 =\int_{\R^3}(\chi_\Omega-\chi_B)
       \left(\frac1{|x|}-\frac1R\right)\dd x\le0.
\end{equation}
By \eqref{eq:remainder-control},
\begin{align}
 2P+5T
 &=2P_B+2(P-P_B)+5T\notag\\
 &\le2P_B+5\bigl((P-P_B)+T\bigr)
 \le2P_B+5\mu Q.\label{eq:weighted-control}
\end{align}
Combining \eqref{eq:relative-virial}--\eqref{eq:weighted-control} and
$P_B=3Z/R$, we obtain
\begin{equation}\label{eq:close}
 3\mu Z\le2P_B+2\mu Q+\frac{3ZQ}{R},
 \qquad
 \mu R\le2+\left(1+\frac{2\mu R}{3Z}\right)Q.
\end{equation}
This proves the lower bound in \eqref{eq:main-bounds}. The upper bound
is \eqref{eq:known-upper}, applied to this constrained minimizer.

For the explicit choice \eqref{eq:chosen-mu}, set $x=Z^{1/3}$. Then
\begin{equation}\label{eq:s-param}
 \kappa R_Z=3x,\qquad
 \mu_ZR_Z=3x-\frac1{3x}>2\quad(Z\ge2).
\end{equation}
For each fixed $Z$, one has
$e_\infty-\mu_Z\ge\kappa/(9Z^{2/3})>0$, so
Lemma~\ref{lem:compactness} applies. Its mass bound need not be uniform
as $Z\to\infty$. The first inequality in \eqref{eq:main-bounds} becomes
\begin{align}
 N_Z-Z
 &\ge\frac{3x-2-\frac1{3x}}{1+\frac2{x^2}-\frac2{9x^4}}
 >\frac{3x-2-\frac1{3x}}{1+\frac2{x^2}}\notag\\
 &=3x-4+\frac{6x^2-19x+24}{3(x^2+2)}>3x-4.
 \label{eq:explicit-lower}
\end{align}
The last quadratic is positive since its discriminant is $-215$.
The same computation also gives the finer bound
\begin{equation}\label{eq:finer-actual}
 N_Z-Z>3Z^{1/3}-2-\frac{19}{3}Z^{-1/3},
\end{equation}
because
\[
 \frac{3x-2-\frac1{3x}}{1+\frac2{x^2}}
 -\left(3x-2-\frac{19}{3x}\right)
 =\frac{4/x^2+38/(3x^3)}{1+2/x^2}>0.
\]

For fixed $Z\ge2$, take $\mu\uparrow e_\infty$ in
\eqref{eq:main-bounds}. Since $N_{\mathrm c}(Z)$ bounds the masses of
all these constrained minimizers, this proves
\eqref{eq:critical-refined}. It makes no assertion about attainment at
$\mu=e_\infty$. Division by $Z^{1/3}$ gives \eqref{eq:liminf}.
The lower bound in \eqref{eq:critical-bounds} and
\eqref{eq:known-upper} imply, for all sufficiently large $Z$,
\[
 Z^{1/3}\le N_{\mathrm c}(Z)-Z\le(8+C)Z^{1/3}.
\]
Taking logarithms proves \eqref{eq:exponent}. Finally,
\eqref{eq:critical-bounds} supplies actual minimizers with
$(N_Z-Z)/Z^{1/3}>3-4Z^{-1/3}$, which rules out every
$b(Z)=o(Z^{1/3})$.
\end{proof}

\section{Exclusion of lower exponents and further consequences}\label{sec:scale}

In this section we give explicit counterexamples to every proposed smaller exponent.
We then relate the lower coefficient to the energy per unit mass
without a nucleus and explain the radius scale in the ball comparison.

For each integer $k\ge2$, set
\begin{equation}\label{eq:counterexample-parameters}
 Z_k=k^3,\qquad
 \mu_k=(36\pi)^{1/3}\left(1-\frac1{9k^2}\right),\qquad
 \Omega_k\in\underset{\Omega\in\A}{\operatorname{argmin}}
                  \bigl\{\E_{k^3}(\Omega)-\mu_k|\Omega|\bigr\}.
\end{equation}
Theorem~\ref{thm:main} makes this choice possible. With $N_k=|\Omega_k|$,
\begin{equation}\label{eq:counterexample-conclusion}
 \E_{k^3}(\Omega_k)=E_{k^3}(N_k),\qquad
 N_k-k^3\ge
 \frac{3k-2-\frac1{3k}}{1+\frac2{k^2}-\frac2{9k^4}}
 >3k-4.
\end{equation}
In particular,
\begin{equation}\label{eq:counterexample-limit}
 N_k-Z_k\longrightarrow\infty,\qquad
 \liminf_{k\to\infty}\frac{N_k-Z_k}{Z_k^{1/3}}\ge3.
\end{equation}
Let $\alpha<1/3$ and $A,B\ge0$ be arbitrary. Define
\begin{equation}\label{eq:prescribed-exponent}
 K_{\alpha,A,B}
 =\left\lceil\max\left\{2,\ 2A,\
                   (2B)^{1/(1-3\alpha)}\right\}\right\rceil.
\end{equation}
For every integer $k\ge K_{\alpha,A,B}$,
\begin{equation}\label{eq:explicit-threshold}
 A\le\frac k2,\qquad Bk^{3\alpha}\le\frac k2,\qquad
 N_k-Z_k>3k-4\ge k.
\end{equation}
Consequently,
\begin{equation}\label{eq:prescribed-failure}
 E_{Z_k}(N_k)\text{ has a minimizer},\qquad
 N_k>Z_k+A+BZ_k^\alpha.
\end{equation}
For the proposed improvement $N\le Z+8+CZ^\alpha$ of
\eqref{eq:known-upper}, it is enough to take
\[
 k\ge\left\lceil\max\{16,(2C)^{1/(1-3\alpha)}\}\right\rceil,
 \qquad Z=k^3.
\]
The nuclear charges in this family are integers; the masses are real,
as in \eqref{eq:constrained}.

More generally, if $b(Z)=o(Z^{1/3})$, then
$b(k^3)/k\to0$, so the same family satisfies
$N_k>Z_k+b(Z_k)$ for every sufficiently large $k$.
This includes bounds of order $Z^{1/3}/\log Z$, not only smaller powers.
Thus the conclusion addresses the exponent question itself.

The coefficient involving $e_\infty$ can also be approached by actual
minimizers. With
\begin{equation}\label{eq:mu-infinity}
 \widetilde\mu_Z=e_\infty\left(1-\frac1{9Z^{2/3}}\right)
 \quad(Z\ge2),
\end{equation}
let $\widetilde N_Z$ be the mass of any corresponding free-mass
minimizer. Then
\begin{equation}\label{eq:actual-infinity}
 \liminf_{Z\to\infty}
 \frac{\widetilde N_Z-Z}{Z^{1/3}}
 \ge \left(\frac3{4\pi}\right)^{1/3}e_\infty.
\end{equation}
Indeed, $\widetilde\mu_ZR_Z\ge\mu_ZR_Z>2$, and
\eqref{eq:main-bounds} applies for each fixed $Z$.

Let $B=B_R$ have volume $Z$, and let $B_+=B_{R_+}$ have volume $Z+q$.
For the shell $S=B_+\setminus B$, Lemma~\ref{lem:neutral} gives
\begin{equation}\label{eq:shell-neutral}
 \Coul_Z(B_+)-\Coul_Z(B)=D(\chi_S).
\end{equation}
Writing $\dd m(r)=4\pi r^2\dd r$ on $[R,R_+]$, Newton's theorem yields
\begin{equation}\label{eq:shell}
 D(\chi_S)=\frac12\int_R^{R_+}\int_R^{R_+}
       \frac{\dd m(r)\dd m(s)}{\max\{r,s\}},\qquad
 \frac{q^2}{2R_+}\le D(\chi_S)\le\frac{q^2}{2R}.
\end{equation}
Furthermore,
\begin{equation}\label{eq:surface}
 0\le\Per(B_+)-\Per(B)=\int_0^q\frac2{R_{Z+t}}\dd t\le\frac{2q}{R}.
\end{equation}
The free-mass competition is therefore between $q^2/(2R)$ and $-\mu q$,
with a surface correction of size $q/R$. The choice $q=\mu R-2$
minimizes the resulting quadratic upper bound and gives a gain of order
$R$ when $\mu$ stays bounded away from zero. Compactness turns this
trial comparison into a statement about actual constrained minimizers.

The exterior estimate in \cite[Section~2]{FNV} is consistent with this
scale. There the estimate
$D(\chi_\Omega-\chi_{B_{R_Z}})\le C(N-Z)$, for $Z,N-Z\ge1$,
is combined with a cutoff at radius $R\gtrsim R_Z$, producing an error
of size $\sqrt{R(N-Z)}$. Theorem~\ref{thm:main} shows that the final
exponent is not merely a loss in that argument: a smaller order is
incompatible with the minimizers supplied by \eqref{eq:grand}.

Neither the construction nor the use of \eqref{eq:known-upper} assumes
that the supremum in \eqref{eq:critical} is attained. The exact leading
constant of $N_{\mathrm c}(Z)-Z$, the shapes of minimizers, and existence
throughout a prescribed interval of masses are separate questions.
The value of the leading coefficient is not determined by the two
bounds. If one uses \cite[Corollary~1.2]{CG}, which identifies
$e_\infty=3(9\pi/5)^{1/3}$, then \eqref{eq:liminf} and
\eqref{eq:actual-infinity} give the further estimate
\begin{equation}\label{eq:CG-coefficient}
 \liminf_{Z\to\infty}\frac{N_{\mathrm c}(Z)-Z}{Z^{1/3}}
 \ge3\left(\frac{27}{20}\right)^{1/3}.
\end{equation}
This last numerical refinement uses that preprint; the exponent
optimality and the explicit bound $N_Z-Z>3Z^{1/3}-4$ are independent
of it.

\

\textbf{Competing interests}: The authors declare that they have no competing interests.

\textbf{Data availability statement}: No data were used to support this study.


\textbf{AI disclosure:} During the preparation of this manuscript, the authors used OpenAI
\ for language and presentation assistance, LaTeX editing, and exploratory discussion of selected
mathematical ideas and technical details. The research questions, proof framework, and main
mathematical ideas originated with the authors. All mathematical statements, proofs, and
computations in the final manuscript were independently verified by the authors, who take
full responsibility for the article.

\end{document}